\documentclass[11pt,a4paper]{amsart}
\usepackage[T1]{fontenc}
\usepackage{lmodern,amssymb}
\usepackage[hcentering,width=153mm,height=237mm,headheight=14pt,headsep=7mm]{geometry}
\usepackage[hidelinks]{hyperref}
\hypersetup{pdftitle={The prosoluble graph of a free profinite group},
  pdfkeywords={free profinite group, prosoluble graph, connected components, wreath product}}
\newtheorem{theorem}{Theorem}
\newtheorem{lemma}[theorem]{Lemma}
\newtheorem{corollary}[theorem]{Corollary}
\newcommand{\Zhat}{\widehat{\mathbb Z}}
\newcommand{\gen}[1]{\overline{\langle #1\rangle}}
\newcommand{\sol}{\mathcal S}
\newcommand{\graph}{\Gamma_{\sol}}

\DeclareMathOperator{\AGL}{AGL}
\newcommand{\orcid}[1]{\href{https://orcid.org/#1}{\textnormal{ORCID #1}}}
\newcommand{\paper}[2]{\href{https://doi.org/#1}{\emph{#2}}}
\title{The prosoluble graph of a free profinite group}

\author[A. Lucchini]{Andrea Lucchini}
\address{Andrea Lucchini, Dipartimento di Matematica ``Tullio Levi-Civita'',
	Universit\`a di Padova, Italy. \orcid{0000-0002-2134-4991}}
\email{lucchini@math.unipd.it}
\begin{document}
\begin{abstract}
Let \(F\) be a free profinite group of finite rank at least two.
We prove that its prosoluble graph has \(2^{\aleph_0}\) connected
components. They are conjugate, dense in \(F\) and of Haar measure
zero. In fact, every ball of radius three is dense in \(F\).
\end{abstract}
\maketitle

\section{Introduction}

Let \(R(G)\) be the largest closed normal prosoluble subgroup of a
profinite group \(G\). The prosoluble graph \(\graph(G)\) has vertex
set \(G\setminus R(G)\). Two distinct vertices \(a,b\) are adjacent if
\(\gen{a,b}\) is prosoluble. For finite insoluble groups, Burness,
Lucchini and Nemmi~\cite[Theorem~1]{BLN} proved that this graph is
connected of diameter at most five. Detomi, Lucchini, Morigi and
Shumyatsky~\cite{DLMS} asked whether the graph can be disconnected
for a profinite group. We give an example already in rank two.

\begin{theorem}\label{main}
Let \(F\) be a free profinite group of finite rank \(d\geq2\) and
let \(x,y\) be distinct members of a free basis. Then \(R(F)=1\).
The elements
\[
                        xy^\lambda\qquad(\lambda\in\Zhat)
\]
lie in pairwise distinct connected components of \(\graph(F)\).
Moreover, \(x\) and \(y\) lie in different components.
\end{theorem}

It follows that the graph has as many components as it has vertices.
The next result shows why these components are hard to distinguish
by looking at individual finite quotients.

\begin{corollary}\label{topology}
The graph \(\graph(F)\) has \(2^{\aleph_0}\) components. They are
conjugate under \(F\), and each has Haar measure zero.
Every ball of radius three is dense in \(F\).
\end{corollary}

In particular, every coset of every open normal subgroup of \(F\)
contains a vertex at distance at most three from any prescribed vertex.
For elements represented by ordinary words there is nevertheless a
simple criterion for membership in the same component.

\begin{corollary}\label{words}
Let \(F_0\) be the dense abstract free group generated by a fixed
free basis of \(F\). Two nonidentity elements of \(F_0\) lie in the
same component of \(\graph(F)\) if and only if they commute.
\end{corollary}

\subsection*{Outline of the proof}
The uniform diameter bound in the finite case suggests a compactness
argument. However, if we choose paths in larger and larger finite
quotients, intermediate vertices may tend to the identity. A limiting
sequence with such a vertex need not give a path in the graph.

We work first on \(F\setminus\{1\}\). Given a hypothetical path,
we choose a finite quotient in which all its vertices have large order.
We then vary the lifts of the free generators to permutation groups
over this quotient. The key is that each step of the path allows
relatively few choices, whereas freeness gives many choices for its
last vertex.

More precisely, suppose \(a=xy^\lambda\) and \(ay^\delta\) are
joined by a path, with \(\delta\ne0\). The pair \(a,y\) is part of
a free basis. We can therefore fix the image of \(a\) and vary the
image of \(y\) without changing the projection of the path to the
chosen quotient. Conjugating a single lift of \(y\) already gives
more images of \(ay^\delta\) than can be reached along the path.

\section{Counting soluble pairs}

We need to control how many permutations can generate a soluble
group together with a given permutation. We first give a small list
of subgroups containing, up to conjugacy, all soluble subgroups
of the symmetric group \(S_n\). The groups on the list need not be soluble.

\begin{lemma}\label{list}
There exists an absolute constant \(C\) such that, for every \(n\geq1\),
there is a family \(\mathcal M_n\) of at most \(4^n\) subgroups of
\(S_n\), each of order at most \(C^n\), with the following property.
Every soluble subgroup of \(S_n\) is contained in a conjugate of
some member of \(\mathcal M_n\).
\end{lemma}

\begin{proof}
A primitive soluble group of degree \(m>1\) has a regular elementary
abelian normal subgroup. The whole
group normalizes this regular subgroup. Identifying the points with
its elements gives \(m=p^a\) and embeds the group in \(\AGL(a,p)\).
Choose \(C\) so that for all such \(m\),
\[
       |\AGL(a,p)|\leq m^{1+\log_2 m}\leq C^{m-1}.
\]
Now assume that $G$ is a transitive imprimitive soluble group. Then there 
exist $s$ primitive soluble groups $G_1,\dots G_s$ of degree $m_1=p_1^{a_1},\dots,m_s=p_s^{a_s}$ such that $\prod_i m_i=n$ and $G$ can be embedded in the iterated wreath product $G_1\wr\cdots \wr G_s$. It follows that $$G\leq  
W=\AGL(a_1,p_1) \wr\cdots \wr \AGL(a_s,p_s)$$ The order of $W$ is at most \(C^{n-1}\),
by induction using $
           (C^{a-1})^b C^{b-1}= C^{ab-1}.$
Each ordered list $(m_1=p_1^{a_1},\dots,m_s=p_s^{a_s})$ of prime powers specifies one such group up to
conjugacy. Since \(ab\geq a+b\) for \(a,b\geq2\), we have
\(\sum_i m_i\leq n\). The number of possible lists is thus at most
\(\sum_{j=1}^n 2^{j-1}<2^n\), by counting all compositions of each
\(j\leq n\). 
Finally, assume that $G$ is intransitive, and take direct products over the orbits. For a fixed ordered
list of orbit sizes \(n_1,\ldots,n_k\) there are at most
\(\prod_i 2^{n_i}=2^n\) choices for the factors. There are at most
\(2^n\) lists of orbit sizes, giving the required bound.
\end{proof}

\begin{lemma}\label{count}
There is an absolute constant \(D\) such that, if \(a\in S_n\)
has \(c\) cycles, including fixed points, then
\[
  \bigl|\{b\in S_n:\langle a,b\rangle\text{ is soluble}\}\bigr|
       \leq D^n n^c .
\]
\end{lemma}

\begin{proof}
If \(\langle a,b\rangle\) is soluble, both \(a\) and \(b\) belong to
some conjugate of a group in the family of Lemma~\ref{list}.

For a fixed \(M\in\mathcal M_n\), the number of its conjugates
containing \(a\) is
\[
  \frac{|a^{S_n}\cap M|\,|C_{S_n}(a)|}{|N_{S_n}(M)|}
  \leq |C_{S_n}(a)|.
\]
Indeed, there are \(|C_{S_n}(a)|\) conjugating permutations for each
element of \(a^{S_n}\cap M\), and each conjugate of \(M\) is counted
\(|N_{S_n}(M)|\) times.

Choose one point from each cycle of \(a\). A permutation commuting
with \(a\) is determined by the images of these \(c\) points. Indeed,
the image of \(v\) determines the image of \(a^i v\) for every \(i\).
Thus \(|C_{S_n}(a)|\leq n^c\).
Each conjugate containing \(a\) contributes at most \(C^n\) choices
for \(b\). We may therefore take \(D=4C\).
\end{proof}

\section{Separating the endpoints}

Recall that \(F\) is torsion-free. Indeed, given \(g\ne1\), choose a
finite quotient in which its image has order \(t>1\). The inverse image
\(U\) of the cyclic group generated by this image is open and free
profinite. The map \(U\to\mathbb Z/t\mathbb Z\) sending \(g\) to \(1\)
lifts to \(U\to\Zhat\), so \(g\) has infinite order. Here we used the
Schreier theorem for open subgroups, which follows from the abstract
Nielsen--Schreier theorem since a subgroup of finite index inherits
the full profinite topology.

\begin{proof}[Proof of Theorem~\ref{main}]
Fix distinct \(\lambda,\mu\in\Zhat\), put \(a=xy^\lambda\) and
\(\delta=\mu-\lambda\). Suppose there is a path of length \(r\) on
the nonidentity elements
\[
        a=g_0,\quad g_1,\quad\ldots,\quad g_r=ay^\delta .
\]
Here \(y^\delta\ne1\), since \(y\) maps to \(1\) under a homomorphism
\(F\to\Zhat\). Put \(t=2(r+1)\). Choose a finite quotient
\(\pi:F\to Q\) such that
\[
      |\pi(g_i)|\geq t\quad(0\leq i\leq r),
      \qquad |\pi(y^\delta)|\geq t .
\]
This is possible since each of the finitely many elements has
infinite order. One first chooses a quotient for each element and
then takes the intersection of the kernels.

Fix \(Q\), write \(m=|Q|\), and let \(n\) tend to infinity. Consider
the regular wreath product
\[
        W=S_n \wr Q\leq S_{nm},
\]
in its action on \(m\) blocks of size \(n\). Let $B=S_n^m$ be the base of this wreath product and let \(\rho:W\to Q\) be the projection.
Every lift of \(q\in Q\) has all its cycle lengths divisible by
\(|q|\). 
 Thus every lift of \(\pi(g_i)\) has at most \(nm/t\) cycles.

\smallskip
\noindent\emph{The upper bound.}
Fix a lift \(\tilde a\) of \(\pi(a)\). Consider all continuous homomorphisms
\(\varphi:F\to W\) with \(\rho\varphi=\pi\) and \(\varphi(a)=\tilde a\).
For each \(i<r\), the pair \(\varphi(g_i),\varphi(g_{i+1})\) generates
a soluble group. Once \(\varphi(g_i)\) is fixed, Lemma~\ref{count}
leaves at most \(D^n (nm)^{nm/t}\) choices for \(\varphi(g_{i+1})\).
Hence there are at most
\[
                     D^{rnm}(nm)^{rnm/t}                       \tag{1}
\]
possible values of \(\varphi(g_r)\). This also counts sequences in
which consecutive images coincide.

\smallskip
\noindent\emph{The lower bound.}
Let \(\tilde y\) be an arbitrary lift of \(\pi(y)\).
Since \(F\) is free profinite, the assignments
\[
x\longmapsto\tilde a\,\tilde y^{-\lambda},
\qquad y\longmapsto\tilde y,
\]
together with an arbitrary choice of lifts of the images
under \(\pi\) of the remaining free generators, define
a continuous homomorphism \(\varphi:F\to W\) satisfying
$
\rho\varphi=\pi$ and
$
\varphi(a)=\tilde a.
$
Consequently,
$
\varphi(g_r)=\tilde a\,\tilde y^\delta.
$
Now fix a lift \(\tilde y\) of \(\pi(y)\).
Since \(B=\ker\rho\), every \(B\)-conjugate of \(\tilde y\)
is also a lift of \(\pi(y)\).
Hence the set of possible values of \(\varphi(g_r)\)
contains
\[
\{\tilde a\,b^{-1}\tilde y^\delta b\mid b\in B\}.
\]
The cardinality of this set is
\[
|B:C_B(\tilde y^\delta)|.
\]
Since \(\tilde y^\delta\) is a lift of \(\pi(y^\delta)\),
it has at most \(nm/t\) cycles. Arguing as in
Lemma~\ref{count}, we obtain
\[
|C_B(\tilde y^\delta)|\leq (nm)^{nm/t}.
\]
Consequently, there are at least
\[
\frac{(n!)^m}{(nm)^{nm/t}} \tag{2}
\]
possible values of \(\varphi(g_r)\).

Combining (1) and (2) and taking \((nm)\)-th roots gives
\[
        n/e\leq (n!)^{1/n}\leq D^r (nm)^{(r+1)/t}=D^r\sqrt{mn}.
\]
This is impossible for large \(n\), since \(m\) and \(r\) are fixed.

The pair \(x,y\) is also separated, since an automorphism fixing \(x\)
and sending \(y\) to \(xy\) would carry a path from \(x\) to \(y\)
to one from \(x\) to \(xy\). Finally, if \(1\ne z\in R(F)\), then
\(\gen{z,g}\) is prosoluble for every \(g\in F\), since its image
modulo \(R(F)\) is procyclic. This would connect all nonidentity
elements. Hence \(R(F)=1\), as required.
\end{proof}

\section{The components}

\begin{proof}[Proof of Corollary~\ref{topology}]
Theorem~\ref{main} gives the lower bound on the number of components.
The reverse inequality follows since \(F\) is countably based, as it
is finitely generated.

Write \(g_p\) for the \(p\)-component of \(g\) in the decomposition of
the procyclic group \(\gen{g}\) as a product of its Sylow subgroups.
For \(g\ne1\), choose \(p\) with \(g_p\ne1\). Also \(x_p\ne1\), since
\(\gen{x}\cong\Zhat\). By the Sylow theorem for profinite groups, there is \(u\in F\) such that
\(g_p\) and \(x_p^u\) belong to the same Sylow pro-\(p\) subgroup.
Thus
\[
                        g,\quad g_p,\quad x_p^u,\quad x^u
\]
is a walk after deleting repetitions. The outer pairs lie in procyclic
groups and the middle pair lies in a pro-\(p\) group. Every component
therefore contains a conjugate of \(x\), proving transitivity.

We next show that every connected component is a Borel
subset of \(F\). Let \((N_j)_{j\geq1}\) be a descending
sequence of open normal subgroups of \(F\) with trivial
intersection. Notice that the set
\[
\mathcal R=\{(a,b)\in F^2\mid
\overline{\langle a,b\rangle}\text{ is prosoluble}\}
\]
is closed, since prosolubility can be tested in the
finite quotients of \(F\).

Fix \(1\ne g\in F\) and, for every \(r,j\geq1\), let
\[
X_{r,j}=\{(g_0,\ldots,g_r)\in(F\setminus N_j)^{r+1}
\mid g_0=g,\ (g_{i-1},g_i)\in\mathcal R
\text{ for }1\leq i\leq r\}.
\]
Clearly \(X_{r,j}\) is compact, and so is its projection
\(Y_{r,j}\) onto the last coordinate.

Since every finite subset of \(F\setminus\{1\}\) is
contained in \(F\setminus N_j\) for some \(j\), the
connected component of \(g\) coincides with
\[
\bigcup_{r,j\geq1}Y_{r,j}.
\]
Thus every connected component is a countable union
of compact sets and hence is measurable.

Finally, since the connected components are conjugate,
they all have the same Haar measure. As there are
infinitely many of them, this measure must be zero.

For density, keep \(g,p\) as above and let \(P\) be a Sylow pro-\(p\)
subgroup containing \(g_p\). Consider any coset \(aN\) of an open
normal subgroup \(N\) of \(F\). A continuous epimorphism
\(F\to\mathbb Z_p\) maps \(aN\) onto an open coset, so we can choose
\(z\in aN\) with nonzero image. Then \(z_p\ne1\), and
\[
                     w=z_p^{[F:N]}\in N\setminus\{1\}
\]
by torsion-freeness. Since \(P\cap N\) is a Sylow pro-\(p\) subgroup
of \(N\), some \(v\in N\) satisfies \(w^v\in P\cap N\).
Now
\[
                       g,\quad g_p,\quad w^v,\quad z^v
\]
gives a walk of length at most three ending in \(aN\).
\end{proof}

\begin{proof}[Proof of Corollary~\ref{words}]
Commuting elements lie in the same component. Suppose \(u,v\in F_0\)
do not commute. By Nielsen--Schreier, the abstract group they
generate is free. It has rank two because it is noncyclic and
two-generated, so \(u,v\) form a free basis. By Marshall Hall's theorem~\cite{Hall,KS}, this subgroup is a free
factor of some finite-index subgroup \(U_0\) of \(F_0\). Thus \(u,v\)
belong to a free profinite basis of the open subgroup \(U=\overline{U_0}\)
of \(F\), since \(U\) is the profinite completion of \(U_0\).

If a path in \(F\) joined \(u\) to \(v\), replace each
intermediate vertex by its \(k\)-th power, where \(k=[F:U]!\).
The coset action puts these powers in \(U\), and torsion-freeness
ensures they are nontrivial.
Each successive pair still generates a prosoluble group. This
contradicts Theorem~\ref{main} applied to \(U\).
\end{proof}

\medskip
\noindent\textbf{Declaration on the use of generative AI.}
The authors used OpenAI's ChatGPT to assist with literature searches,
the development and checking of proofs, computations in finite cases,
and the organization and editing of the manuscript. The authors take
full responsibility for the originality, accuracy and integrity of the
manuscript, including all results, proofs and references.

\end{document}